\documentclass[10pt,letterpaper]{amsart}
\usepackage[english]{babel}
\usepackage[letterpaper,top=1.5cm,bottom=1.5cm,left=1.5cm,right=1.5cm,marginparwidth=2cm]{geometry}
\usepackage{amsmath}
\usepackage{graphicx}
\usepackage{amscd,amsthm,amsfonts,graphicx,latexsym,,enumitem,imakeidx}
\usepackage{tikz-cd}
\usepackage{blindtext}
\usepackage{amssymb,amsfonts}
\usepackage[all,arc]{xy}
\usepackage{mathrsfs}
\usepackage{cite}
\usepackage{enumitem}
\newlist{steps}{enumerate}{1}
\setlist[steps, 1]{label = Step \arabic*:}
\usepackage[colorlinks=true, allcolors=blue]{hyperref}
\title[Termination of flips for uniruled generalized log canonical pairs]{ Termination of flips for uniruled generalized log canonical pairs with positive dimensional maximal rationally connected fibration}
\author{Phan Quoc Bao Tran}
\address{Mathematisches Institut \\University of Bern \\
Bern, Switzerland}
\email{phan.tran@unibe.ch}
\date{December, 2026}
\thanks{The author was funded by Schweizerischer Nationalfonds [10005432] and [229554].}

\DeclareMathOperator{\Max}{max}

\DeclareMathOperator{\Spec}{Spec}
\DeclareMathOperator{\Supp}{Supp}

\DeclareMathOperator{\Det}{Det}
\DeclareMathOperator{\Dim}{dim}
\DeclareMathOperator{\Codim}{codim}

\DeclareMathOperator{\Sing}{Sing}

\DeclareMathOperator{\Nklt}{Nklt}
\DeclareMathOperator{\Exc}{Exc}
\DeclareMathOperator{\Ram}{Ram}
\DeclareMathOperator{\Der}{Der}
\DeclareMathOperator{\ord}{ord}
\DeclareMathOperator{\coeff}{coeff}
\newtheorem{theor}{Theorem}[section]
\newtheorem{defin}[theor]{Definition}

\newtheorem{lemma}[theor]{Lemma}
\newtheorem{propo}[theor]{Proposition}
\newtheorem{remar}[theor]{Remark}

\newtheorem{conje}[theor]{Conjecture}
\newtheorem{const}[theor]{Construction}
\begin{document}
\maketitle
\begin{abstract}
In this paper, we study the termination of flips for a projective NQC generalized log canonical pair $(X,B+\mathbf{M})$ of dimension $n$, in the case that $X$ is uniruled and the maximal rationally connected fibration of $X$ is over a variety of positive dimension $d$. We assume the termination of flips in dimension at most $n-1$. When $d = 1$, we prove that every sequence of $(K_X+B+M_X)$-flips terminates. When $d \geq 2$, we use the foliation of the fibration to prove that the special termination of foliations and the termination of foliated flips imply the termination of these flips. For fivefolds with rational boundary and rational nef part, we prove these two statements for every $d \geq 2$, and thus every sequence of these flips terminates.
\end{abstract}
\section{Introduction}
Let $(X,B+\mathbf{M})$ be a projective generalized log canonical (lc) pair of dimension $n$, where $\mathbf{M}$ is a nef $b$-divisor with trace $M_X$ (cf. \cite{BZ}[Definition 1.4]). The pair is \textbf{NQC} if $\mathbf{M}$ is a nonnegative real combination of nef Cartier $b$-divisors, and it is \textbf{rational} if moreover this combination is rational and $B$ is a $\mathbb{Q}$-divisor. Then could every sequence of $(K_X+B+M_X)$-flips
\begin{center}
$X = X_0 \dasharrow X_1 \dasharrow X_2 \dasharrow \cdots$
\end{center}
terminate ? In dimension three, this is the theorem of Chen and Tsakanikas in \cite{CT}[Theorem 1.2], and they also proved the pseudo-effective case in dimension four. For lc fourfold pairs, OpenAI proved termination of flips in the projective case with rational boundary in \cite{OAI1}. Liu proved that every relative $(K_X+B)$-MMP for an lc fourfold pair $(X,B)/U$ with real boundary terminates (see \cite{LiuReal}[Theorem 1.3]). For projective $\mathbb{Q}$-factorial generalized lc fourfold pairs with rational boundary and rational nef part, termination of flips follows from \cite{OAI2}[Theorem 1.1]. In higher dimension, the termination of flips is still a question in general, and we use it in lower dimension as an assumption:
\begin{conje}[Termination in dimension at most $m$]\label{termination-lower}
Every sequence of flips of projective NQC $\mathbb{Q}$-factorial generalized Kawamata log terminal (klt) pairs of dimension at most $m$ terminates.
\end{conje}
Notice that by \cite{CT}[Theorem 1.2], Conjecture \ref{termination-lower} holds for $m = 3$, and by \cite{OAI2}[Theorem 1.1] it holds for the rational pairs with $m = 4$. In this paper, we would like to consider the case that $X$ is uniruled. Let $\varphi : X \dasharrow S$ be the \textbf{maximal rationally connected (MRC) fibration} of $X$ (cf. \cite{KMM2}). The general fibers of $\varphi$ are rationally connected, and by the theorem of Graber, Harris and Starr in \cite{GHS}[Corollary 1.4], the base $S$ is not uniruled. We assume that $d = \Dim S > 0$, i.e., $X$ is not rationally connected, and we denote $r = n-d$. Throughout the paper, $(X,B+\mathbf{M})$ is NQC with $X$ uniruled, and $d$ and $r$ are as above. When $d = 1$, the termination in lower dimension is enough. When $d \geq 2$, the fibration $\varphi$ defines an algebraically integrable foliation $\mathcal{F}$ of rank $r$. By the canonical bundle formula for foliations, we can compare $K_X$ with $K_{\mathcal{F}}$, and we obtain a family of adjoint foliated structures between $(X,B+\mathbf{M})$ and $\mathcal{F}$, with adjoint divisor always $K_X+B+M_X$. By increasing the parameter from zero to one, we reduce the flips to flips of the foliation. Then we need two inputs: the special termination of foliations and the termination of foliated flips (cf. Conjectures \ref{special-termination-conj} and \ref{foliated-termination-conj}). Our main result is:
\begin{theor}\label{main-general}
Assume Conjecture \ref{termination-lower} for $m = n-1$.
\begin{enumerate}
\item[(1)] If $d = 1$, then every sequence of $(K_X+B+M_X)$-flips terminates.
\item[(2)] Let $d \geq 2$ and suppose that $(X,B+\mathbf{M})$ is $\mathbb{Q}$-factorial and generalized klt. If the special termination of foliations of rank $r$ holds in dimension $n$, then after finitely many flips, the remaining flips are flips for $K_{\mathcal{F}} + B + M_X + N_X$. Here $\mathbf{N}$ is a nef part from the base, which is zero if the base has nonnegative Kodaira dimension, and the generalized foliated pair is lc near the flipping loci.
\item[(3)] Let $d \geq 2$. If the special termination of foliations and the termination of foliated flips of rank $r$ hold in dimension $n$, then every sequence of $(K_X+B+M_X)$-flips terminates.
\end{enumerate}
\end{theor}
Notice that the termination of foliated flips of rank $r$ follows from Conjecture \ref{termination-lower} for $m = r$ (cf. Proposition \ref{foliated-termination}). Moreover, if $(X,B+\mathbf{M})$ is rational, then every pair, structure and threshold in our proofs is rational, thus we only need the conjectures in the rational case. Now we come to fivefolds, where we prove the special termination of foliations for every $d \geq 2$:
\begin{theor}\label{main-fivefold}
Let $n = 5$ and suppose that $(X,B+\mathbf{M})$ is rational. Then for every $1 \leq d \leq 4$, every sequence of $(K_X+B+M_X)$-flips terminates.
\end{theor}
Notice that we need no assumption on the Kodaira dimension of the base. Indeed, in the case $d \leq 3$ the nonvanishing holds for surfaces and threefolds, thus we have $\mathbf{N} = 0$. In the case $d = 4$, the nef part $\mathbf{N}$ comes from a minimal model of the base (cf. Proposition \ref{compensation}), and we prove the special termination of foliations with this nef part. The proofs of these theorems are composed of several modern techniques: the termination of fourfold flips in \cite{OAI2}, the special termination in \cite{LMT}, the restriction of the divisorial negative part in \cite{HMX18}, the ascending chain condition in \cite{BZ}, and the minimal model program for adjoint foliated structures and for foliations in \cite{CHLMSX}, \cite{CLSS}, \cite{CS2} and \cite{CHLX}.
 \subsection{Outline of the proof:}
 Precisely talking, we will give a ``plan'' for the proof of the theorems above:
\begin{const}\label{constr-plan}
We consider the following diagram:
\begin{center}
\begin{tikzcd}
X_i \arrow[dashed]{r}{\varphi_i} & S \\
W \arrow{u}{p} \arrow[swap]{r}{q} & S^{\prime} \arrow[swap]{u}{\mu}
\end{tikzcd}
\end{center}
Here we have:
\begin{enumerate}
 \item $(X_i,B_i+\mathbf{M})$ is the $i$-th pair of the flips, $\mathbb{Q}$-factorial and generalized klt after the lifting.
 \item $\varphi_i$ is the MRC fibration and $S$ is smooth projective of dimension $d$ and not uniruled.
 \item $\mu : S^{\prime} \to S$ is a birational morphism such that $K_{S^{\prime}} \sim_{\mathbb{Q}} D \geq 0$, or such that $K_{S^{\prime}}$ has a weak Zariski decomposition.
 \item $p$ and $q$ resolve the indeterminacy of $\mu^{-1} \circ \varphi_i$, and $W$ is smooth.
 \end{enumerate}
 \end{const}
 Moreover, in order to prove the case $d = 1$, we will point out that the flips which dominate the curve terminate over its function field, and that the divisorial negative part of an adjoint divisor puts the vertical flips over finitely many points. Thus the special termination finishes the proof. For the case $d \geq 2$, we do not change the sequence of flips, we only change the singularities that we use to study it. At every threshold of the parameter, the special termination excludes the bad locus, and the uniform gap gives only finitely many thresholds. Then we make the final flips global on projective models, where the termination of foliated flips applies. For Theorem \ref{main-fivefold}, the special termination is reduced to foliations of rank one, of rank two or of corank one on fourfolds. For them we use a foliated version of the difficulty of Alexeev, Hacon and Kawamata in \cite{AHK}, as in \cite{OAI2}, where the new points are a level which depends on the base, a vertical divisor rank and a conductor estimate, and the final foliated flips terminate by the method of Cascini and Spicer in \cite{CS2}.
\par\smallskip
\noindent\textbf{Related work.}
Liu \cite{LiuMM} proves the existence of minimal models for pseudo-effective
lc foliated triples of arbitrary rank on potentially klt projective varieties.
His proof uses a very general scaling divisor. A common feature of his
argument and Section~\ref{sec:special} below is the use of adjunction to
study repeated intersections of the flipping loci with lc centers.
Here we fix an arbitrary sequence of flips. The interpolation in
Section~\ref{sec:foliation} keeps the adjoint divisor fixed up to linear
equivalence, and the argument on the strata uses the difficulty of
Definition~\ref{def-difficulty}.
 \section*{Acknowledgement}
I thank Paolo Cascini for several discussions and encouragement during the time I was visiting YMSC in China. Part of this work was done when I was at YMSC, I thank Caucher Birkar for the invitation and the opportunity to do research in such a great environment. I thank Jihao Liu for helpful correspondence and for drawing my attention to his recent work on the termination of fivefold flips. Opus 5.5 was used for developing and improving the writing of section 5. 
\section{The case that the base is a curve}\label{sec:curve}
In this section, we prove Theorem \ref{main-general}(1). Our purpose is to see that only finitely many flips are horizontal, and that the vertical flips are over a fixed finite set of points. Here $B \geq 0$ is an $\mathbb{R}$-divisor. A \textbf{flip} of $(X,B+\mathbf{M})$ is a diagram $X \xrightarrow{f} Z \xleftarrow{f^+} X^+$ of small projective birational morphisms such that $-(K_X+B+M_X)$ is $f$-ample and $K_{X^+}+B^++M_{X^+}$ is $f^+$-ample, with $B^+$ the strict transform of $B$. We call $\Exc(f)$ and $\Exc(f^+)$ the \textbf{flipping locus} and the \textbf{flipped locus}. We denote the generalized discrepancy of a divisorial valuation $E$ by $a(E,X,B+\mathbf{M})$, which does not decrease under a flip by the negativity lemma (cf. \cite{KM}[Lemma 3.38]). First we lift the flips to $\mathbb{Q}$-factorial models:
\begin{propo}\label{lifting}
Assume Conjecture \ref{termination-lower} for $m = n-1$. Let $X_i \xrightarrow{f_i} Z_i \xleftarrow{f^+_i} X_{i+1}$ be a sequence of flips of projective NQC generalized lc pairs $(X_i,B_i+\mathbf{M})$ of dimension at most $n$. Then there are projective $\mathbb{Q}$-factorial NQC generalized divisorial log terminal (dlt) pairs $(Y_i,\Delta_i+\mathbf{M})$ and birational morphisms $\rho_i : Y_i \to X_i$ with $K_{Y_i}+\Delta_i+M_{Y_i} = \rho^*_i(K_{X_i}+B_i+M_{X_i})$, such that every exceptional divisor of $\rho_i$ is a component of $\lfloor \Delta_i \rfloor$ and $Y_i \dasharrow Y_{i+1}$ is a non-empty finite sequence of flips and divisorial contractions of $(K_Y+\Delta+M_Y)$-negative extremal rays over $Z_i$. Moreover, after finitely many steps, every step is a flip such that the flipping locus and the flipped locus do not intersect $\lfloor \Delta \rfloor$, and it is a flip of the generalized klt pair $(Y,\Delta - \lfloor \Delta \rfloor + \mathbf{M})$.
\end{propo}
\begin{proof}
The first part is \cite{LMT}[Lemma 3.2], where we start with a generalized dlt blow-up $\rho_0$ such that every exceptional divisor has coefficient one in $\Delta_0$. Its assumption holds, since by Conjecture \ref{termination-lower} every minimal model program of a smooth projective variety of dimension at most $n-1$ with pseudo-effective canonical divisor terminates with a minimal model. Notice that $Y_i \dasharrow Y_{i+1}$ is non-empty, since $K_{Y_i}+\Delta_i+M_{Y_i}$ is negative on a curve mapping onto a curve contracted by $f_i$. Since the Picard number drops under a divisorial contraction, after finitely many steps every step is a flip. By Conjecture \ref{termination-lower}, the special termination of Lazi\'c, Moraga and Tsakanikas in \cite{LMT}[Theorem 1.2] holds in dimension at most $n$, and after finitely many flips the flipping locus and the flipped locus do not intersect $\Nklt(Y,\Delta+\mathbf{M}) = \lfloor \Delta \rfloor$ (cf. \cite{LMT}[Remark 2.7]). This implies $\lfloor \Delta \rfloor.\Gamma = 0$ for every flipping or flipped curve $\Gamma$, and $(Y,\Delta - \lfloor \Delta \rfloor + \mathbf{M})$ is generalized klt.
\end{proof}
By Proposition \ref{lifting}, an infinite sequence of flips of $(X,B+\mathbf{M})$ gives an infinite sequence of flips of projective $\mathbb{Q}$-factorial NQC generalized klt pairs on varieties birational to $X$. Thus from now on, we assume Conjecture \ref{termination-lower} for $m = n-1$. We also assume that $(X,B+\mathbf{M})$ is such a pair, and that every flip is the flip of a $(K_X+B+M_X)$-negative extremal ray, so that these properties are preserved (cf. \cite{BZ}[Section 4]). Then $(X,B)$ is klt by negativity.
\begin{propo}\label{morphism-curve}
Let $(X,B+\mathbf{M})$ be a projective $\mathbb{Q}$-factorial NQC generalized klt pair such that the base of the MRC fibration $\varphi : X \dasharrow C$ is a curve. Then $g(C) \geq 1$, $\varphi$ is a morphism, and every flip of a $(K_X+B+M_X)$-negative extremal ray is over $C$.
\end{propo}
\begin{proof}
By \cite{GHS}[Corollary 1.4], $C$ is not uniruled, thus $g(C) \geq 1$ and every rational curve is contracted to a point of $C$. Let $p : W \to X$ be a resolution of $\varphi$. Since $(X,B)$ is klt, every fiber of $p$ is rationally chain connected by \cite{HM}[Corollary 1.6], thus it is contracted by $\varphi \circ p$. By the rigidity lemma, $\varphi$ is a morphism. Moreover, by the cone theorem of generalized pairs in \cite{CHLX}[Theorem 2.1.1], the extremal ray of a flip is spanned by a rational curve. Thus every curve contracted by the flip is contracted by $\varphi$, and by the rigidity lemma again the base of the flip maps to $C$.
\end{proof}
From now on, let $X_i \xrightarrow{f_i} Z_i \xleftarrow{f^+_i} X_{i+1}$ be a sequence of flips of pairs $(X_i,B_i+\mathbf{M})$ as above, with $\pi_i : X_i \to C$. A flip is \textbf{vertical} if $\pi_i(\Exc(f_i))$ is finite, and \textbf{horizontal} otherwise.
\begin{propo}\label{horizontal}
Only finitely many flips are horizontal.
\end{propo}
\begin{proof}
Let $K = \mathbb{C}(C)$, and fix an isomorphism of fields $\overline{K} \simeq \mathbb{C}$. Then the geometric generic fiber of $(X_i,B_i+\mathbf{M})$ is a projective NQC generalized klt pair of dimension $n-1$ over $\mathbb{C}$. A horizontal flip induces a flip of this pair, while a vertical flip induces an isomorphism. Suppose that infinitely many flips are horizontal. Then by the first part of Proposition \ref{lifting}, we get an infinite sequence of flips and divisorial contractions of negative extremal rays of a projective $\mathbb{Q}$-factorial NQC generalized dlt pair of dimension $n-1$. Since the Picard number drops under a divisorial contraction, after finitely many steps we get an infinite sequence of flips of $\mathbb{Q}$-factorial pairs. By \cite{LMT}[Lemma 5.2], this contradicts to Conjecture \ref{termination-lower}.
\end{proof}
Now we come to the vertical flips. First we treat the flips over a fixed point:
\begin{propo}\label{vertical-point}
For every point $y \in C$, after finitely many flips no flipping locus intersects $\pi^{-1}_i(y)$.
\end{propo}
\begin{proof}
We use the strategy of Birkar in \cite{Bir07}. Let $I$ be the set of the coefficients of $B_0$. Consider the sequences of flips over $C$ of projective $\mathbb{Q}$-factorial generalized klt pairs $(X_i,B_i+\mathbf{M})$ of dimension $n$ with coefficients in $I$ and with the fixed nef part $\mathbf{M}$, together with integral divisors $P_i \geq 0$ supported in $\pi^{-1}_i(y)$, such that:
\begin{enumerate}
\item[(1)] $P_{i+1}$ is the strict transform of $P_i$, and $P_i.\Gamma = 0$ for every flipping or flipped curve $\Gamma$.
\item[(2)] Infinitely many flipping loci intersect $\pi^{-1}_i(y)$, and no flipping locus intersects a component of $\pi^{-1}_i(y)$ outside $\Supp P_i$.
\end{enumerate}
Suppose that the proposition fails. Then the original sequence with $P_i = \pi^*_i(y)$ is such a sequence. We divide the proof into several steps.\\
\\
\textbf{Step 1.} We prove that every such sequence has a threshold. By (1), every flip is also a flip of $(X_i,B_i+tP_i+\mathbf{M})$ for every $t \geq 0$, thus the generalized lc threshold of $P_i$ with respect to $(X_i,B_i+\mathbf{M})$ does not decrease along the flips. Notice that $P_i \neq 0$ by (2). By the theorem of Birkar and Zhang in \cite{BZ}[Theorem 1.5], these thresholds belong to a set satisfying the ascending chain condition, which only depends on $n$, $I$ and $\mathbf{M}$. Thus the thresholds are equal to a number $c$ after finitely many flips, and we can choose a sequence such that $c$ is maximal.\\
\\
\textbf{Step 2.} We prove that the lifted flips give a new sequence with (1). By Proposition \ref{lifting} for the generalized lc pairs $(X_i,B_i+cP_i+\mathbf{M})$, after finitely many steps we get a sequence of flips over $C$ of generalized klt pairs $(Y_j,\Delta_j - \lfloor \Delta_j \rfloor + \mathbf{M})$, where $Y_j$ runs over the models of all the steps, and the flipping and flipped loci do not intersect $\lfloor \Delta_j \rfloor$. Let $P^{\prime}_j$ be the part of the strict transform of $P_i$ which is not supported in $\lfloor \Delta_j \rfloor$, and $B^{\prime}_j = \Delta_j - \lfloor \Delta_j \rfloor - cP^{\prime}_j$. Since every exceptional divisor of $\rho_i$ is a component of $\lfloor \Delta_i \rfloor$, we have that $B^{\prime}_j \geq 0$ is a part of the strict transform of $B_i$, with coefficients in $I$. By (1) and the contraction theorem in \cite{CHLX}[Theorem 2.1.1], $P_i$ is the pull-back of a $\mathbb{Q}$-divisor on $Z_i$. Its pull-back to $Y_j$ is numerically trivial over $Z_i$, and it differs from $P^{\prime}_j$ by a divisor supported in $\lfloor \Delta_j \rfloor$. Thus $P^{\prime}_j.\Gamma = 0$ for every flipping or flipped curve $\Gamma$, and the flips are flips of the generalized klt pairs $(Y_j,B^{\prime}_j+\mathbf{M})$.\\
\\
\textbf{Step 3.} We prove that the new sequence satisfies (2), which is a contradiction. Since $K_{Y_i}+\Delta_i+M_{Y_i}$ is numerically trivial over $X_i$, every flipping or flipped curve of a step of $Y_i \dasharrow Y_{i+1}$ lies over $f_i(\Exc(f_i))$. Moreover, this divisor is not nef over any neighbourhood of a point of $f_i(\Exc(f_i))$, and it becomes nef over $Z_i$ on $Y_{i+1}$, thus the exceptional locus of at least one step intersects the fiber over this point. This implies that infinitely many flipping loci intersect the fiber of $Y_j$ over $y$. Now a component of this fiber outside $\Supp P^{\prime}_j$ is a component of $\lfloor \Delta_j \rfloor$, or the strict transform of a component $F$ of $\pi^{-1}_i(y)$ outside $\Supp P_i$. In the second case, we have $F \cap \Exc(f_i) = \emptyset$ by (2), thus $f_i(F)$ does not intersect $f_i(\Exc(f_i))$ and no step intersects the strict transform of $F$. Hence the pairs $(Y_j,B^{\prime}_j+\mathbf{M})$ with the divisors $P^{\prime}_j$ satisfy (1) and (2). Since $(Y_j,B^{\prime}_j + cP^{\prime}_j+\mathbf{M})$ is generalized klt, the threshold of this sequence is larger than $c$, which contradicts to the choice of $c$.
\end{proof}
To finish the proof, we need to prove that only finitely many points carry flips. Let $\pi : W \to X_0$ be a log resolution of $(X_0,B_0)$ with divisorial exceptional locus such that $\mathbf{M}$ descends to $W$, and write $K_W + \Theta + M_W = \pi^*(K_{X_0}+B_0+M_{X_0}) + E$, where $\Theta \geq 0$ and $E \geq 0$ have no common component and $E$ is $\pi$-exceptional. Notice that the coefficients of $\Theta$ are less than one. Let $U \subseteq C$ be a dense open subset over which $W$ and every stratum of $\Exc(\pi) \cup \Supp \Theta$ are smooth.
\begin{propo}\label{finite-support}
After finitely many flips, every flip is over the finite set $C \setminus U$.
\end{propo}
\begin{proof}
By Proposition \ref{horizontal}, we may assume that the flips are vertical. Suppose that a flipping locus intersects the fiber over a point $y \in U$ for the first time, at the flip $f_i$. Since the previous flips are over finitely many points, $X_i$ is isomorphic to $X_0$ over a neighbourhood of $y$, and we replace $U$ by this neighbourhood. Let $\Gamma_0$ be a curve contracted by $f_i$ over $y$. Let $A$ be an ample $\mathbb{R}$-divisor on $X_i$, the sum of a large multiple of the pull-back of an ample divisor on $Z_i$ and of a small ample $\mathbb{R}$-divisor, and $L = K_{X_i}+B_i+M_{X_i}+A$. Since $f_i$ is an isomorphism on the generic fiber of $\pi_i$, we can choose $A$ such that $L$ is a $\mathbb{Q}$-divisor which is ample on this generic fiber, and $L.\Gamma_0 < 0$. We divide the proof into several steps.\\
\\
\textbf{Step 1.} We prove that we can add a prime divisor of the fiber which lies over $\Gamma_0$. Let $\widetilde{\Gamma} \subseteq W_y$ be a curve mapping onto $\Gamma_0$ and $w \in \widetilde{\Gamma}$ a point. Let $\Sigma$ be a general complete intersection curve through $w$ in the smallest stratum of $\Exc(\pi) \cup \Supp \Theta$ containing $w$, which is $W$ if there is no such stratum. After shrinking $U$, $\Sigma$ is \'etale over $U$ with normal crossings with $\Exc(\pi) \cup \Supp \Theta$. Let $\beta : W^{\prime} \to W$ be the blow-up of $\Sigma$ with exceptional divisor $G$, and write $K_{W^{\prime}} + \Theta^{\prime} + M_{W^{\prime}} = \beta^*\pi^*(K_{X_0}+B_0+M_{X_0}) + E^{\prime}$ as above. Then $W^{\prime}$ and every stratum of $\Exc(\pi \circ \beta) \cup \Supp \Theta^{\prime}$ are smooth over $U$, and $\beta_y : W^{\prime}_y \to W_y$ is the blow-up of the points of $\Sigma \cap W_y$. Let $T$ be the exceptional divisor of $\beta_y$ over $w$.\\
\\
\textbf{Step 2.} We prove that the negative part of $\beta^*\pi^*L|_{W^{\prime}_y}$ is zero. Since $X_0$ is $\mathbb{Q}$-factorial, there is an exceptional divisor $\Xi \geq 0$ of $\pi \circ \beta$ such that $-\Xi$ is ample over $X_0$. Since $M_{W^{\prime}}$ is nef and $A$ is ample, the divisor $M_{W^{\prime}} + \beta^*\pi^*A - \delta\Xi$ is ample over $U$ for $\delta > 0$ small. We choose $\mathbb{Q}$-divisors $\Theta^{\prime\prime} \geq \Theta^{\prime}$ and $E^{\prime\prime} \geq E^{\prime}$ with the same supports, which are close to $\Theta^{\prime}$ and $E^{\prime}$. Then for $\delta$ rational, $\beta^*\pi^*L + E^{\prime\prime} - K_{W^{\prime}} - \Theta^{\prime\prime} - \delta\Xi$ is a $\mathbb{Q}$-divisor which is ample over $U$. For a general $H$ in the linear system of its $k$-th multiple with $k$ large and divisible, let $\Delta = \Theta^{\prime\prime} + \delta\Xi + \frac{1}{k}H$. After shrinking $U$, the pair $(W^{\prime},\Delta)$ is log smooth over $U$ with coefficients in $[0,1]$, and $K_{W^{\prime}} + \Delta \sim_{\mathbb{Q}} \beta^*\pi^*L + E^{\prime\prime}$. On the generic fiber, this divisor is the pull-back of an ample divisor plus an effective exceptional divisor, thus its divisorial negative part in the sense of \cite{Nak}[Chapter III] is $E^{\prime\prime}$. Since $E^{\prime\prime}$ is horizontal and the fibers of $W^{\prime}$ over $U$ are irreducible, the negative part of $K_{W^{\prime}} + \Delta$ over $U$ is also $E^{\prime\prime}$. Now by the restriction theorem of Hacon, McKernan and Xu in \cite{HMX18}[Lemma 2.3.2], the negative part of $(\beta^*\pi^*L + E^{\prime\prime})|_{W^{\prime}_y}$ is $E^{\prime\prime}|_{W^{\prime}_y}$. Thus the negative part of $\beta^*\pi^*L|_{W^{\prime}_y}$ is zero.\\
\\
\textbf{Step 3.} We prove that the negative part of $\beta^*\pi^*L|_{W^{\prime}_y}$ contains $T$, which is a contradiction. Let $A_y$ be an ample divisor on $W_y$ and $\eta > 0$ such that $\beta^*_yA_y - \eta\Exc(\beta_y)$ is ample. Let $D^{\prime} \geq 0$ be numerically equivalent to $\beta^*\pi^*L|_{W^{\prime}_y} + \epsilon(\beta^*_yA_y - \eta\Exc(\beta_y))$ with $\epsilon > 0$. Then $D = \beta_{y*}D^{\prime}$ is numerically equivalent to $\pi^*L|_{W_y} + \epsilon A_y$, and $D^{\prime} = \beta^*_yD - \epsilon\eta\Exc(\beta_y)$. Let $\gamma : V \to W_y$ be a resolution of the blow-up of $\widetilde{\Gamma}$, $R$ the prime exceptional divisor which dominates $\widetilde{\Gamma}$ and $\Gamma^{\prime} \subseteq R$ a general complete intersection curve, of degree $\delta^{\prime}$ over $\widetilde{\Gamma}$. Let $\mu$ be the multiplicity of $D$ along $\widetilde{\Gamma}$. Since $\gamma^*D - \mu R$ is effective and does not contain $R$, we get $(\gamma^*D - \mu R).\Gamma^{\prime} \geq 0$. If $\delta_0$ is the degree of $\widetilde{\Gamma}$ over $\Gamma_0$, this implies
\begin{center}
$\mu(-R.\Gamma^{\prime}) \geq -\delta^{\prime}D.\widetilde{\Gamma} = -\delta^{\prime}(\delta_0 L.\Gamma_0 + \epsilon A_y.\widetilde{\Gamma}) \geq -\frac{1}{2}\delta_0\delta^{\prime}L.\Gamma_0 > 0$
\end{center}
for $\epsilon$ small. Thus the multiplicity of $D$ at $w$ is at least $\mu \geq c_0$, where $c_0 > 0$ does not depend on $\epsilon$ and $D^{\prime}$, and the coefficient of $T$ in $D^{\prime}$ is at least $c_0 - \epsilon\eta$. Hence the coefficient of $T$ in the negative part of $\beta^*\pi^*L|_{W^{\prime}_y}$ is at least $c_0$, which contradicts to Step 2.
\end{proof}
\begin{proof}[Proof of Theorem \ref{main-general}(1)]
By Proposition \ref{lifting}, we may assume that $(X,B+\mathbf{M})$ is $\mathbb{Q}$-factorial and generalized klt. By Propositions \ref{morphism-curve}, \ref{horizontal} and \ref{finite-support}, after finitely many flips all the flips are over finitely many points. By Proposition \ref{vertical-point}, only finitely many flips are over each of these points. Thus the sequence terminates.
\end{proof}
\section{The foliation of the MRC fibration}\label{sec:foliation}
In this section, we set up the foliation induced by the MRC fibration, and we compare $K_X$ with $K_{\mathcal{F}}$. From now on, $X_i \xrightarrow{f_i} Z_i \xleftarrow{f^+_i} X_{i+1}$ is a sequence of flips of projective $\mathbb{Q}$-factorial NQC generalized klt pairs $(X_i,B_i+\mathbf{M})$ of dimension $n$. Let $\varphi : X \dasharrow S$ be the MRC fibration with $d = \Dim S \geq 2$, and $r = n-d$. First we recall the notions on foliations that we need.
\begin{defin}\label{def-foliation}
Let $X$ be a normal variety.
\begin{enumerate}
\item[(1)] A \textbf{foliation} on $X$ is a saturated subsheaf $T_{\mathcal{F}} \subseteq T_X$ which is closed under the Lie bracket. Its canonical divisor $K_{\mathcal{F}}$ satisfies $O_X(-K_{\mathcal{F}}) \cong \Det T_{\mathcal{F}}$, and it is \textbf{algebraically integrable} if it is induced by a dominant rational map.
\item[(2)] A divisorial valuation $E$ is \textbf{invariant}, and $\epsilon(E) = 0$, if it is tangent to $\mathcal{F}$. Otherwise $\epsilon(E) = 1$.
\item[(3)] The \textbf{adjoint foliated structures} $(X,\mathcal{F},B,\mathbf{M},t)$ are as in \cite{CHLMSX}[Definitions 2.6 to 2.10], with adjoint divisor $(1-t)K_X + tK_{\mathcal{F}} + B + M_X$. Their log discrepancies use the constant $1-t+t\epsilon(E)$ in place of the constant $1$.
\end{enumerate}
\end{defin}
Notice that for the foliation of a map, $E$ is invariant iff its restriction to the function field of the base is not trivial. Now we come to our foliation. The \textbf{MRC foliation} $\mathcal{F}_i$ is the saturation of $\Der_{\mathbb{C}(S)}\mathbb{C}(X_i)$. It has rank $r$, its general leaves are rationally connected, and $\mathcal{F}_{i+1}$ is the strict transform of $\mathcal{F}_i$. Let $X_i \xleftarrow{p} W \xrightarrow{q} S^{\prime}$ be as in Construction \ref{constr-plan}. Then the relative canonical formula of Druel in \cite{Dru}[Notation 2.7 and equation (2.2)] gives
\begin{center}
$K_W = K_{\mathcal{F}_W} + q^*K_{S^{\prime}} + \Ram(q)$,
\end{center}
where $\Ram(q) \geq 0$ is invariant. By \cite{GHS}[Corollary 1.4] and \cite{BDPP}[Corollary 0.3], $K_S$ is pseudo-effective.
\begin{propo}\label{compensation}
We have $K_{X_i} \sim_{\mathbb{Q}} K_{\mathcal{F}_i} + R_i + N_{X_i}$, where $R_i \geq 0$ is invariant, $R_{i+1}$ is the strict transform of $R_i$, and $\mathbf{N}$ is a fixed nef $\mathbb{Q}$-Cartier $b$-divisor from the base. Moreover, if $K_{S^{\prime}} \sim_{\mathbb{Q}} D_{S^{\prime}} \geq 0$, then we can take $\mathbf{N} = 0$.
\end{propo}
\begin{proof}
By Conjecture \ref{termination-lower} for $m = d$, a minimal model program of $S$ terminates with a minimal model, since $K_S$ is pseudo-effective. After replacing $S^{\prime}$, its canonical divisor pulls back to a nef $\mathbb{Q}$-divisor $P$ on $S^{\prime}$, and $K_{S^{\prime}} \sim_{\mathbb{Q}} P + D_{S^{\prime}}$ with $D_{S^{\prime}} \geq 0$, since the minimal model has terminal singularities. We take $N_W = q^*P$, and we push forward $K_W \sim_{\mathbb{Q}} K_{\mathcal{F}_W} + \Ram(q) + q^*D_{S^{\prime}} + q^*P$ to $X_i$. Since the flips are small, $R_{i+1}$ is the strict transform of $R_i$. In the second case, we use the same formula with $P = 0$.
\end{proof}
\begin{remar}\label{nonvanishing}
Notice that the hypothesis $K_{S^{\prime}} \sim_{\mathbb{Q}} D_{S^{\prime}} \geq 0$ means that the base has nonnegative Kodaira dimension. It holds if $d = 2$ by the classification of surfaces, and if $d = 3$ by the nonvanishing theorem of Miyaoka and Kawamata in \cite{Miy} and \cite{Kaw92}. In the case $d = 4$ we do not know this hypothesis, thus we must keep the nef part $\mathbf{N}$.
\end{remar}
Now we interpolate between $(X_i,B_i+\mathbf{M})$ and $\mathcal{F}_i$. We consider
\begin{center}
$\mathfrak{A}_i(t) = (X_i,\mathcal{F}_i,B_i+tR_i,\mathbf{M}+t\mathbf{N},t)$ and $0 \leq t \leq 1$.
\end{center}
Since its adjoint divisor is $\mathbb{Q}$-linearly equivalent to $K_{X_i}+B_i+M_{X_i}$ we have that all the original flips are flips for every $\mathfrak{A}_i(t)$. Let $R_E \geq 0$ be the coefficient of $E$ in $R$ on a model where $E$ is a divisor. Then the log discrepancy of $E$ for $\mathfrak{A}_i(t)$ is
\begin{center}
$\ell_i(t,E) = A_i(E) - t(R_E + 1 - \epsilon(E))$ and $A_i(E) = 1 + a(E,X_i,B_i+\mathbf{M})$.
\end{center}
We will use the following consequences of this formula:
\begin{enumerate}
\item[(1)] A noninvariant $E$ has $\ell_i(t,E) = A_i(E) > 0$, thus every non-klt place is invariant.
\item[(2)] An invariant prime divisor $D$ has $\ell_i(t,D) = 1 - \coeff_DB_i - t(1+\coeff_DR_i)$.
\item[(3)] The log discrepancies do not decrease along the flips.
\item[(4)] By \cite{CHLMSX}[Lemma 2.14], on an open subset the threshold of $\mathfrak{A}_i(t)$ in $t$ is attained and positive, and it is rational if $(X,B+\mathbf{M})$ is rational.
\end{enumerate}
\section{Reduction to the special termination of foliations}\label{sec:reduction}
In this section, we prove Theorem \ref{main-general}(2). Its only missing input is the following special termination.
\begin{conje}[Special termination of foliations of rank $r$ in dimension $n$]\label{special-termination-conj}
Let $0 < c < 1$ be a real number and consider a sequence of flips of projective $\mathbb{Q}$-factorial varieties of dimension $n$ for lc adjoint foliated structures $\mathfrak{B}_i = (Y_i,\mathcal{G}_i,\Theta_i,\mathbf{M}+c\mathbf{N},c)$, such that:
\begin{enumerate}
\item[(1)] $\mathcal{G}_i$ is the strict transform of an algebraically integrable foliation of rank $r$ with rationally connected general leaves.
\item[(2)] $\Theta_i$ is the strict transform of $\Theta_0 \geq 0$, and $\mathbf{M}$ and $\mathbf{N}$ are fixed NQC nef $b$-divisors.
\item[(3)] Every lc place is invariant.
\end{enumerate}
Then after finitely many flips, the flipping and flipped loci do not intersect $\Nklt(\mathfrak{B}_i)$.
\end{conje}
Notice that this is a statement in dimension $n-1$. Indeed, on a modification in \cite{CHLMSX}[Theorem 3.6], the non-klt locus is a union of invariant divisors. By the adjunction in \cite{CHLMSX}[Theorem 1.8], these divisors and their strata carry lc adjoint structures, with coefficients in a set satisfying the descending chain condition (cf. \cite{CLSS}[Theorems 4.1 and 4.11]). The induced maps on them are not flips, but the comparison of the two adjoint divisors restricts to them, and this is enough (cf. Section \ref{sec:special}).
\begin{propo}\label{threshold-iteration}
Assume Conjecture \ref{special-termination-conj} for the rank $r$ in dimension $n$. Then after finitely many flips, there are open subsets $U_i \subseteq X_i$, which contain the flipping and flipped loci and are identified by the flips, such that $R_i|_{U_i} = 0$, no component of $B_i|_{U_i}$ is invariant and $\mathfrak{A}_i(1)$ is lc on $U_i$.
\end{propo}
\begin{proof}
Suppose that $\mathfrak{A}_i(c_0)$ is klt outside a closed subset $F_i$ which the flips do not intersect, and let $c > c_0$ be the largest parameter such that $\mathfrak{A}_i(c)$ is lc outside $F_i$. Notice that we can start with $c_0 = 0$ and $F_i = \emptyset$, since $(X_i,B_i+\mathbf{M})$ is generalized klt. We divide the proof into several steps.\\
\\
\textbf{Step 1.} We prove that the structure at $c$ can be made lc everywhere. By the uniform gap theorem in \cite{CLSS}[Theorem 5.1], for every set $\Gamma$ satisfying the descending chain condition there is $0 < \tau < 1$, which only depends on the dimension and on $\Gamma$, with the following property. Let $\mathfrak{C} = (Y,\mathcal{G},\Theta,\mathbf{L})(t)$ and $\mathfrak{C}^{\prime} = (Y,\mathcal{G},\Theta^{\prime},\mathbf{L}^{\prime})(t^{\prime})$ be two algebraically integrable normalized foliated structures in the sense of \cite{CLSS}[Definition 3.12], such that the coefficients of $\Theta$ and of $\mathbf{L}$ and the parameter $t$ belong to $\Gamma$. Suppose that $\Theta \geq \Theta^{\prime} \geq (1-\tau)\Theta$, $t \geq t^{\prime} \geq (1-\tau)t$, and that $\mathbf{L} - \mathbf{L}^{\prime}$ and $\mathbf{L}^{\prime} - (1-\tau)\mathbf{L}$ are nef. If $\mathfrak{C}^{\prime}$ is lc, then we have that $\mathfrak{C}$ is also lc. We call this property the uniform gap at the parameter $t$. Notice that for a parameter $t < 1$, the normalized structure of an adjoint structure has the same data, with the invariant part of the boundary divided by $1-t$. Now we take $\Gamma$ which contains the data of the normalized structure at $c$ and the coefficient one. We choose $s < c$ close to $c$, and we take the modification in \cite{CHLMSX}[Theorem 3.6] which extracts the non-klt places of $\mathfrak{A}_i(s)$. Since $X_i$ is $\mathbb{Q}$-factorial, it is an isomorphism outside $F_i$. On this modification, we take the extracted divisors as boundary. Then the structure at $s$ is lc, and for $s$ close to $c$ it lies between the structure at $c$ and its rescaling by $1-\tau$ in the sense above, which implies that the structure at $c$ is lc. Moreover, its adjoint divisor differs from the pull-back of $K_{X_i}+B_i+M_{X_i}$ by a divisor $C_i \leq 0$ over $F_i$, thus the flips lift. Indeed, we take this modification $h_i : Y_i \to X_i$ for one index $i$. Since it is an isomorphism outside $F_i$ and the flips do not intersect $F_i$, we get the next model $Y_{i+1}$ by gluing $Y_i$ outside the flipping locus with a neighbourhood of the flipped locus in $X_{i+1}$, where the induced map is the original flip near the flipping locus and an isomorphism elsewhere. Since $X_i$ is $\mathbb{Q}$-factorial, there is an exceptional divisor $\Xi \geq 0$ of $h_i$ such that $-\Xi$ is ample over $X_i$. Notice that it is supported over $F_i$ and the relative ampleness is local on the base, thus $Y_{i+1}$ and the base of the lifted flip are projective. Moreover, since $Y_{i+1}$ is the union of two open subsets which are isomorphic to open subsets of $Y_i$ and of $X_{i+1}$, we have that it is $\mathbb{Q}$-factorial. Now since a lifted flipping curve $\Gamma$ does not intersect the exceptional locus of $h_i$, we get $D.\Gamma = h_{i*}D.h_i(\Gamma)$ for every divisor $D$ on $Y_i$, which implies that the lifted flipping curves are numerically proportional and they span an extremal ray. Notice that being lc is a local property, and every next model is locally isomorphic to the first one or to an open subset of $X_j \setminus F_j$, thus the lifted structures are lc. Since $C_j = 0$ near the flipping and flipped loci, we get that the lifted flips are flips of the lifted structures. In particular, we do not need a minimal model program for this lifting.\\
\\
\textbf{Step 2.} We prove that the threshold can be increased. By the consequence (1), every lc place of the lifted structures is invariant. Thus by Conjecture \ref{special-termination-conj} for the lifted flips, after finitely many flips they do not intersect the new non-klt locus. Now we add its image to $F_i$, and we repeat with $c_0 = c$.\\
\\
\textbf{Step 3.} We prove that there are only finitely many thresholds. If they converge to $a < 1$, then the uniform gap at the parameter $a$ makes $\mathfrak{A}(a)$ lc earlier, which is a contradiction. If they converge to $1$, then by the consequence (2), every invariant prime divisor $D$ which intersects $U_i$ has $1 - \coeff_DB_i - t(1+\coeff_DR_i) \geq 0$ for $t$ close to one, thus $\coeff_DB_i = \coeff_DR_i = 0$. In this situation, the uniform gap at the parameter one gives the same contradiction. Thus the last threshold is $c = 1$.
\end{proof}
\begin{proof}[Proof of Theorem \ref{main-general}(2)]
By Proposition \ref{compensation}, we have $K_{X_i} \sim_{\mathbb{Q}} K_{\mathcal{F}_i} + R_i + N_{X_i}$, with $\mathbf{N} = 0$ if the base has nonnegative Kodaira dimension. Then Proposition \ref{threshold-iteration} gives $(K_{X_i}+B_i+M_{X_i})|_{U_i} \sim_{\mathbb{Q}} (K_{\mathcal{F}_i} + B_i + M_{X_i} + N_{X_i})|_{U_i}$, and the generalized foliated pair is lc on $U_i$.
\end{proof}
\section{The special termination of foliations on fivefolds}\label{sec:special}
In this section, let $n = 5$. We prove Conjecture \ref{special-termination-conj} for $1 \leq r \leq 3$, in the rational case (cf. Theorem \ref{special-termination}). By the remark after the conjecture, we need to control the induced maps on the invariant divisors and their strata. Their foliations are of three types:
\begin{enumerate}
\item[(R)] Foliations of rank one on fourfolds, induced by a map to a threefold, when $r = 1$.
\item[(Q)] Foliations of rank two on fourfolds, induced by a map to a surface, when $r = 2$.
\item[(C)] Foliations of corank one on threefolds and fourfolds, induced by a map to a curve, when $r = 3$.
\end{enumerate}
The proof is similar to \cite{OAI2}, thus we explain the difficulty and three changes.
\subsection{The difficulty}
Let $0 < c < 1$ be a rational number and $T = 1-c$. Let $\mathfrak{Y} = (Y,\mathcal{G},\Lambda,\mathbf{M},c)$ be an adjoint structure with the nef part $\mathbf{M}$, where $\mathcal{G}$ is the foliation of a dominant rational map from $Y$ to the base $S$, of type (R), (Q) or (C). Let $a(v)$ be the discrepancy of a divisorial valuation $v$ and $\kappa(v) = T + c\epsilon(v)$, so that $a(v) + \kappa(v)$ is its log discrepancy. If $R(v)$ is the order of the conormal determinant along $v$, then we have
\begin{center}
$a(v) = a(v,Y,\Lambda+\mathbf{M}) - cR(v)$.
\end{center}
The structure is \textbf{terminal} if it is klt and $a(v) > 0$ for every exceptional $v$.\\
\\
\textbf{The first change.} The level depends on the base. Let $\tau(v) = 1$ if $v$ is noninvariant or its center on the base is a divisor, and $\tau(v) = T$ otherwise. Notice that in the case (C) we have $\tau \equiv 1$. We also fix a positive integer $q$ with $qT \in \mathbb{Z}$, which will be chosen in the proof of Theorem \ref{difficulty-termination}.
\begin{defin}\label{def-counted}
A valuation $v$ is \textbf{counted} if $0 < a(v) < \tau(v)$. Its \textbf{weight} is $w(v) = \lceil q(\tau(v) - a(v)) \rceil$.
\end{defin}
Let $Z$ be a general subvariety of codimension two of a boundary component $D$ with coefficient $b$. Since the nef part descends outside a closed subset of codimension two, it descends at the general point of $Z$, and it does not change the discrepancies there (cf. \cite{OAI2}[Proposition 6.1]). Thus the counted valuations with center $Z$ are the echoes of Alexeev, Hacon and Kawamata in \cite{AHK}[Example 1.4] and their variants. They are monomial in two normal coordinates with weights $(g,m)$, and there are four cases for their discrepancies:
\begin{enumerate}
\item[(1)] $g(T-b) + T(m-1)$, if $D$ is invariant and $Z$ maps to a subvariety of codimension two of the base.
\item[(2)] $c + g(T-b) + (m-1)$, if $D$ is invariant and $Z$ maps onto a divisor of the base.
\item[(3)] $g(1-b) + T(m-1)$, if $D$ is noninvariant and $Z$ is vertical.
\item[(4)] $g(1-b) + (m-1)$, if $D$ is noninvariant and $Z$ is horizontal.
\end{enumerate}
Here $Z$ is \textbf{vertical} if it does not dominate the base, and \textbf{horizontal} otherwise. We call their total weight the \textbf{generic weight} of $D$ along $Z$. Let $w_z(a) = \Max\lbrace \lceil q(z-a) \rceil, 0 \rbrace$ for $z \in \lbrace T,1 \rbrace$. Then in the cases (1), (3) and (4), it is respectively
\begin{center}
$I(b) = \sum_g w_T(g(T-b))$, $V(b) = \sum_{\gcd(g,m) = 1} w_1(g(1-b) + T(m-1))$ and $H(b) = \sum_g w_1(g(1-b))$,
\end{center}
and the formula of $I(b)$ also covers the case (2). Notice that these sums are finite, the first term of each of them, i.e., the term with $g = m = 1$, is $\lceil qb \rceil$, and we have $V(b) \geq H(b)$. Now we have a lemma for the four cases above:
\begin{lemma}\label{generic-echoes}
Let $\mathfrak{Y}$ be Kawamata log terminal and let
$Z \subset D$ be a subvariety of codimension two in $Y$,
where $D$ is a component of $\Lambda$ with coefficient $b$.
Suppose that at the generic point of $Z$:
\begin{enumerate}
    \item $Y$ and $D$ are smooth and $\mathcal{G}$ is regular,
    \item the nef part descends,
    \item $D$ is the only component of $\Lambda$ passing
    through $Z$, and
    \item $D$ is invariant or transverse to $\mathcal{G}$.
\end{enumerate}
Then every counted valuation with center $Z$ is a monomial
valuation $v_{g,m}$ in two coordinates, where $g$
is its weight on a local equation of $D$ and $m$ is its
weight on the second coordinate.

In particular, we have that the generic weight of $D$ along $Z$ is
\begin{center}
    $\begin{cases}
        I(b) & \text{in cases (1) and (2)},\\
        V(b) & \text{in case (3)},\\
        H(b) & \text{in case (4)}.
    \end{cases}$
\end{center}

Moreover, let $Z'$ be a subvariety of codimension two
in $Y$ which is not contained in $\Supp\Lambda$.
Suppose that at the generic point of $Z'$, $Y$ is smooth,
$\mathcal{G}$ is regular and the nef part descends.
Then no counted valuation has center $Z'$.
\end{lemma}

\begin{proof}
We start with the local description of the foliation. Since $\mathcal{G}$ is regular at the generic point of $Z$, we have that near this point it is induced by a smooth morphism to a smooth germ. Thus we get its conormal determinant is the wedge product of the differentials of the local first integrals. Now let $v$ be a monomial valuation in coordinates which contain the first integrals vanishing on $Z$. Then we have that $R(v)$ is the sum of their values minus one, and $R(v) = 0$ if no first integral vanishes on $Z$. Now in the four cases above, we have that the equation of $D$ and the second coordinate are respectively two first integrals, a first integral and a coordinate of the leaves, a coordinate of the leaves and a first integral and two coordinates of the leaves. Since $a(v_{g,m},Y,0) = g+m-1$ and $\ord_{v_{g,m}}\Lambda = gb$, we get the four formulas by $T + c = 1$. In the case that $v$ is not monomial, with values $\alpha$ and $\beta$ on the two coordinates, we have $a(v,Y,0) \geq \alpha+\beta$ since $Y$ is smooth, and the same computation with $b < \kappa(D)$ gives $a(v) \geq \tau(v)$. Now we add the weights over $g$ and $m$. Since $w_1(c+a) = w_T(a)$, we then have $I(b)$ in the cases (1) and (2), $V(b)$ in the case (3) and $H(b)$ in the case (4). For the case that the subvariety is not contained in $\Supp \Lambda$, the same computation with $b = 0$ gives no counted valuation.
\end{proof}
\textbf{The second change.} Over a curve or a surface, a vertical subvariety of a noninvariant $D$ carries more counted valuations than a horizontal one, since $V(b) \geq H(b)$. Since the number of vertical prime divisors of $D^{\nu}$ changes under modifications, we need the following rank.
\begin{defin}\label{def-vertical-rank}
Let $D^{\nu}$ be the normalization of $D$, and take a resolution of $D^{\nu}$ on which the map to the base is a morphism. The \textbf{vertical divisor rank} $\nu(D^{\nu})$ is the rank of the vertical divisor classes, minus the number of vertical exceptional divisors.
\end{defin}
Here a prime divisor of the resolution is vertical if it does not dominate the base, as above. For a boundary component $D$, we denote its coefficient by $b_D$ and the rank of the classes of prime divisors of $D^{\nu}$ in $H_{2k-2}(D^{\nu},\mathbb{Q})$ by $a(D^{\nu})$, where $k = \Dim D$. We use the same notation $a(\cdot)$ for every projective variety of pure dimension. Notice that the vertical divisor rank does not depend on the resolution, and it grows exactly by the number of new vertical divisors. Precisely, we have the following lemma:
\begin{lemma}\label{vertical-rank}
Let $D$ be a boundary component of dimension $k \geq 2$, and $\sigma : W \to D^{\nu}$ be a resolution as in Definition \ref{def-vertical-rank}. Then $\nu(D^{\nu}) \geq 0$ does not depend on $W$. Moreover, for a birational morphism $D^{\prime} \to D^{\nu}$ of normal varieties with $e_h$ horizontal and $e_v$ vertical exceptional prime divisors, we have
\begin{center}
$a(D^{\prime}) - a(D^{\nu}) = e_h + e_v$ and $\nu(D^{\prime}) - \nu(D^{\nu}) = e_v$.
\end{center}
If $D^{\nu}$ is generically finite over the base, then $\nu(D^{\nu}) = a(D^{\nu})$.
\end{lemma}
\begin{proof}
Let $W^{\prime} \to W$ be a birational morphism of smooth models. We know that $N^1(W^{\prime})_{\mathbb{Q}}$ is the direct sum of the pull-back of $N^1(W)_{\mathbb{Q}}$ and of the span of the exceptional classes, which are independent. Moreover, the pull-back of a vertical prime divisor only involves vertical exceptional divisors. Thus the rank of the vertical classes grows exactly by the number of the vertical exceptional divisors, which implies that $\nu(D^{\nu})$ does not depend on $W$. Notice that it is nonnegative, since the classes of the vertical $\sigma$-exceptional divisors are independent. By the Borel-Moore localization sequence, we have $a(D^{\nu}) = \rho(W) - e$, where $e$ is the number of $\sigma$-exceptional prime divisors, and thus the two formulas follow on a common resolution. In the case that $D^{\nu}$ is generically finite over the base, every prime divisor is vertical, hence we get $\nu(D^{\nu}) = \rho(W) - e = a(D^{\nu})$.
\end{proof}
\begin{defin}\label{def-difficulty}
The \textbf{capacity} of a boundary component $D$ with coefficient $b$ is
\begin{center}
$\mathcal{C}(D,b) = I(b)a(D^{\nu})$ if $D$ is invariant, and $\mathcal{C}(D,b) = H(b)a(D^{\nu}) + (V(b) - H(b))\nu(D^{\nu})$ otherwise.
\end{center}
The \textbf{difficulty} of a terminal structure $\mathfrak{Y}$ is
\begin{center}
$d(\mathfrak{Y}) = \sum_D \mathcal{C}(D,b_D) + \sum_{\Codim c(v) \geq 3} w(v) + \sum_{\Codim Z = 2}\left( \sum_{c(v) = Z} w(v) - Q(Z) \right)$,
\end{center}
where the sums are over the counted valuations, $c(v)$ is the center of $v$ and $Q(Z)$ is the sum of the generic weights of the branches along $Z$. Here a \textbf{branch} along $Z$ is a prime divisor of the normalization of a boundary component $D$ which dominates $Z$. Its generic weight is $I(b_D)$ if $D$ is invariant, $V(b_D)$ if $D$ is noninvariant and $Z$ is vertical, and $H(b_D)$ if $D$ is noninvariant and $Z$ is horizontal.
\end{defin}
Notice that in the case (R), a noninvariant $D$ is generically finite over the base, thus its capacity is $V(b)a(D^{\nu})$ by Lemma \ref{vertical-rank}. Moreover, each bracket in the difficulty vanishes at a general $Z$ by Lemma \ref{generic-echoes}.
\begin{lemma}\label{difficulty-model}
Only finitely many terms of $d(\mathfrak{Y})$ are nonzero, and $d(\mathfrak{Y})$ does not depend on the model, i.e., it does not change under a crepant birational map of terminal structures which is an isomorphism in codimension one.
\end{lemma}
\begin{proof}
We divide the proof into two steps.\\
\\
\textbf{Step 1.} We prove that only finitely many terms are nonzero. Consider the union of $\Sing Y$, the singular locus of $\mathcal{G}$, the locus where the nef part does not descend, the singular locus of $\Supp \Lambda$ and the tangency loci of the noninvariant components. Since it has codimension at least two, only finitely many subvarieties of codimension two do not satisfy the hypotheses of Lemma \ref{generic-echoes}. For the other valuations, we use a toroidal model as in \cite{OAI2}[Proposition 6.1]. By Abramovich, Denef and Karu in \cite{ADK}[Theorem 1.1] in the cases (R) and (Q), and by an embedded resolution of finitely many fibers in the case (C), there are smooth models $h : W \to Y$ and $S^{\prime} \to S$ and a toroidal morphism $(W,A) \to (S^{\prime},\Delta)$ which induces the foliation. Here the nef part descends to $W$, and $A$ contains the exceptional divisors and the strict transform of $\Supp \Lambda$. Let $v$ be a valuation which is exceptional over $W$, with the values $n_j = v(A_j)$ on the components of $A$. Since the toroidal foliated pair is lc by Chang and Chen in \cite{CC}[Proposition 4.31], we get
\begin{center}
$a(v) = \ell_W(v) - c\ell_{S^{\prime}}(v) + \sum_j \ell_jn_j - \kappa(v)$ and $0 \leq \ell_{S^{\prime}}(v) \leq \ell_W(v)$.
\end{center}
Here $\ell_j > 0$ is the log discrepancy of $A_j$ for $\mathfrak{Y}$, $\ell_W(v) \in \mathbb{Z}_{\geq 0}$ is the log discrepancy of $v$ for $(W,A)$ and $\ell_{S^{\prime}}(v)$ is the log discrepancy of the restriction of $v$ to $S^{\prime}$ for $(S^{\prime},\Delta)$. If $\ell_W(v) = 0$, then $v$ is monomial on a stratum of $A$, and $a(v) < 1$ bounds the values $n_j$. If $\ell_W(v) \geq 1$, then a counted $v$ lies over a general subvariety of codimension two of one component of $\Lambda$. Thus outside the valuations of Lemma \ref{generic-echoes}, we can see that there are only finitely many counted valuations.\\
\\
\textbf{Step 2.} We prove that the difficulty does not depend on the model. Notice that the weights only depend on the valuations. However, the subvarieties of codimension two and their branches may change, since the normalization of a boundary component $D$ may get new prime divisors. By Lemma \ref{vertical-rank}, we have that the capacity of $D$ grows exactly by the generic weights of the new branches, and thus the difficulty does not depend on the model.
\end{proof}
\textbf{The third change.} Where several extracted branches intersect, the counted valuations may not cover the generic weights. This loss is controlled by the conductor, as in the branch inequality in \cite{OAI2}[Theorem 5.1]. In our applications, $\mathfrak{Y}$ is a crepant terminalization of a klt structure on a projective $\mathbb{Q}$-factorial variety $X$ with klt singularities, and $\Lambda = \Lambda_G + \Lambda_O$. Here we have $\Lambda_G \geq 0$ is the part of $\Lambda$ on the extracted divisors, $\Lambda_O \geq 0$ is the strict transform of the original boundary and $q\Lambda_O$ has integral coefficients. Let $G$ be the union of the extracted divisors with positive coefficient. First we give the local estimate.
\begin{lemma}\label{local-conductor}
Let $Z$ be a subvariety of codimension two, along which $G$ has $r_G(Z)$ branches. Then we have
\begin{center}
$\sum_{c(v) = Z} w(v) - Q(Z) \geq -\Max\lbrace r_G(Z) - 1, 0 \rbrace$.
\end{center}
\end{lemma}
\begin{proof}
We divide the proof into several steps.\\
\\
\textbf{Step 1.} We reduce to a smooth cover of the transverse germ. At the situation where the nef part does not descend, it only lowers the discrepancies by \cite{OAI2}[Lemma 3.2], i.e., it raises the weights. Thus we may assume that the nef part descends at $Z$. Locally at $Z$, we pass to a smooth cover of the transverse germ. Precisely, let $K = \mathbb{C}(Z)$ and consider the completion $\widehat{O}_{Y,Z}$, which is a klt surface germ over $K$. After a finite Galois extension $K^{\prime}/K$, it is the ring of invariants of $\widetilde{O} = K^{\prime}[[x,y]]$ under a finite group $\Phi$ acting without pseudo-reflections. Since the cover is \'etale in codimension one, the boundary pulls back with the same coefficients. For a valuation $\widetilde{v}$ over $v$ with ramification index $e$, we have $a(\widetilde{v}) + \kappa = e(a(v) + \kappa)$. This implies $a(v) \leq a(\widetilde{v})$, i.e., the weights can only increase from the cover to $Y$. Moreover, distinct $\Phi$-invariant valuations restrict to distinct valuations with center $Z$. Now let $\omega$ be a primitive generator of the conormal determinant of the foliation on $\widetilde{O}$, $v_0$ be the valuation of the blow-up of the origin and $k_1$ be the order of $\omega$ along $v_0$.\\
\\
\textbf{Step 2.} We prove that the blow-up of the origin covers the first terms $\lceil qb \rceil$ of all the generic weights, up to a rounding loss of at most $r_G(Z) - 1$. Let $m_i \geq 1$ be the multiplicities of the branches on the cover, with coefficients $b_i$. By terminality, we have $a(v_0) = 1 - ck_1 - \sum_i m_ib_i > 0$. Notice that $k_1 \geq 1$ if $\tau(v_0) = T$, since at least two first integrals vanish on $Z$. Thus we get $\tau(v_0) - a(v_0) \geq \sum_i m_ib_i$. Now the first term of the generic weight of the $j$-th branch is $\lceil qb_j \rceil$, and $qb_j \in \mathbb{Z}$ for the branches of $\Lambda_O$, hence by the elementary inequality
\begin{center}
$\lceil \sum^r_{j=1} u_j \rceil \geq \sum^r_{j=1} \lceil u_j \rceil - (r-1)$,
\end{center}
the valuation $v_0$ covers all the first terms with a loss of at most $\Max\lbrace r_G(Z) - 1, 0 \rbrace$. To finish the proof, we need to cover the higher terms without any loss. They are carried by distinct $\Phi$-invariant monomial valuations, which are defined by the leaf and by the unique branch with a large coefficient.\\
\\
\textbf{Step 3.} We cover the higher terms when $k_1 \geq 1$. In this case, we have $\sum_i m_ib_i < T$, i.e., all the coefficients are below $T$. Since a branch with a higher term has $b > \frac{T}{2}$, there is at most one such branch, which we call the heavy branch, and it is smooth, say $(x = 0)$. For $g \geq 2$, let $v_g$ be the valuation of the blow-up of $(x,y^g)$. Since $k_1 \geq 1$, all the coefficients of $\omega$ lie in the maximal ideal. Moreover, $\omega \wedge dx$ vanishes along $(x = 0)$ if the heavy branch is invariant. Thus the order of $\omega$ along $v_g$ is at least one, and at least $g$ if the heavy branch is invariant. From this, we get $a(v_g) \leq g(1-b) - c$, or $a(v_g) \leq g(T-b)$ if the heavy branch is invariant, which covers the $g$-th term for both values of $\tau(v_g)$. Notice that this step contains the new situation of the case (Q). Indeed, at a subvariety which maps to a point of a surface base, both first integrals vanish. Thus the conormal determinant vanishes along the blow-up of the origin, and the heavy branch is treated at the level $T$, as in the case (R).\\
\\
\textbf{Step 4.} We cover the higher terms when $k_1 = 0$. In this case, the foliation is regular at the generic point of $Z$ on the cover, and at most one local first integral vanishes on $Z$. First we treat the case that no first integral vanishes on $Z$, which only happens in the cases (Q) and (C). In this case, $Z$ is horizontal and every valuation with center $Z$ is noninvariant with the usual discrepancy. Thus all the generic weights of the branches are $H(b)$, at most one branch has $b > \frac{1}{2}$, and the valuations $v_g$ as in Step 3 cover its higher terms with $a(v_g) \leq g(1-b)$. Now we consider the case that a first integral $t$ vanishes on $Z$. Then every valuation $v$ with center $Z$ has $\tau(v) = 1$ and $R(v) = v(t) - 1$. The only invariant branch is $(t = 0)$, with coefficient $b_0$. Moreover, $Z$ is vertical, thus the generic weights of the noninvariant branches are the $V(b_i)$. For $1 \leq p \leq m$ with $\gcd(p,m) = 1$, let $\rho_{p,m}$ be the monomial valuation with $\rho(x) = p$ and $\rho(t) = m$. It does not depend on $x$, and we have
\begin{center}
$a(\rho_{p,m}) \leq U - mb_0 - p\sum_i b_i$ and $U = p + T(m-1)$.
\end{center}
Notice that this valuation is shared by several branches. Indeed, it carries the $m$-th term of $I(b_0)$ if $p = 1$, and the terms of index $(p,m)$ of the $V(b_i)$. Their arguments are $U - mb_0$ and $U - pb_i$. Let $\xi = q(U-1)$, which is an integer since $qT \in \mathbb{Z}$, and let $u_j = qmb_0$ or $u_j = qpb_j$. Then the $l \geq 1$ positive terms carried by $\rho_{p,m}$ satisfy
\begin{center}
$\lceil \sum_j u_j \rceil - \xi - \sum_j(\lceil u_j \rceil - \xi) \geq (l-1)(\xi-1) \geq 0$ if $(p,m) \neq (1,1)$.
\end{center}
Thus the shared valuations lose nothing. Now the remaining terms have index $(g,m)$ with $g > m$. Since they need $b > \frac{1}{2}$, they belong to one smooth noninvariant branch $(f = 0)$, which is the heavy branch, and they are carried by the monomial valuations in $f$ and $t$ with weights $(g,m)$, or in $x$ and $f$ if $(f = 0)$ is tangent to $(t = 0)$, with $a \leq g(1-b) + T(m-1)$. Notice that all the valuations that we use are defined by the maximal ideal, the leaf and the heavy branch. Hence they are $\Phi$-invariant, and we get the inequality.
\end{proof}
Now we combine the local estimates. Let $k = \Dim G$, with components $G_j$, and
\begin{center}
$P(G) = \sum_j a(G^{\nu}_j)$ and $\theta(G) = \Dim \mathrm{Gr}^W_{2k-2}H^{2k-1}(G,\mathbb{Q})$,
\end{center}
where $W$ is the weight filtration of Deligne.
\begin{lemma}\label{global-conductor}
We have $d(\mathfrak{Y}) \geq a(G) \geq 0$. In particular, the difficulty is nonnegative.
\end{lemma}
\begin{proof}
We divide the proof into several steps.\\
\\
\textbf{Step 1.} We compute the total loss. By Lemma \ref{local-conductor}, it is at most $R(G) = \sum_Z (r_G(Z) - 1)$, where $Z$ runs over the components of the conductor of $G^{\nu} \to G$. Since a normal projective variety of dimension $k$ has pure $H^{2k-1}$, the homology sequence of the normalization and the strictness of the morphisms of mixed Hodge structures give
\begin{center}
$R(G) - P(G) = \theta(G) - a(G)$.
\end{center}
\textbf{Step 2.} We bound $\theta(G)$. Since $X$ is $\mathbb{Q}$-factorial with rational singularities, $H^{2k}(X)$ is pure, thus $\theta(G)$ is bounded by the image of the cohomology of $Y$. By Park and Popa in \cite{PP}[Corollary 7.5 and Proposition 12.1], this image only comes from the marked subvarieties $\Pi \subseteq G$ of codimension three, where $Y$ is not a rational homology manifold. There it is bounded by the rank $\delta_{\Pi}$ of the class group of $\widehat{O}_{Y,\Pi}$ (cf. \cite{BGLM}[Proposition 2.12]).\\
\\
\textbf{Step 3.} We prove the inequality. By Lyu and Murayama in \cite{LM}[Corollary 22.3 and Theorem 11.1], $\Spec \widehat{O}_{Y,\Pi}$ has a small projective $\mathbb{Q}$-factorialization with at least $\delta_{\Pi}$ exceptional curves. At the generic point of such a curve, the blow-up of the origin of a smooth cover gives a valuation $v$ with center $\Pi$ and $0 < a(v) \leq \tau(v) - b$, as in Step 2 of Lemma \ref{local-conductor}. Thus $\Pi$ is the center of $\delta_{\Pi}$ distinct valuations of weight at least $\lceil qb \rceil \geq 1$. Moreover, every component of $G$ has capacity at least $a(G^{\nu}_j)$, since the first terms are $\lceil qb \rceil \geq 1$ and $V(b) \geq H(b)$. Hence we get
\begin{center}
$d(\mathfrak{Y}) \geq P(G) - R(G) + \sum_{\Pi}\delta_{\Pi} \geq a(G) \geq 0$.
\end{center}
\end{proof}
\subsection{The termination and the weak flips}
With the difficulty above, we can prove the termination for the three types.
\begin{theor}\label{difficulty-termination}
Let $X_i \xrightarrow{f_i} Z_i \xleftarrow{f^+_i} X_{i+1}$ be a sequence of flips of klt adjoint foliated structures $(X_i,\mathcal{F}_i,B_i,\mathbf{M},c)$. Suppose that the $X_i$ are projective $\mathbb{Q}$-factorial with klt singularities, $\mathcal{F}_i$ is the strict transform of a foliation of type (R), (Q) or (C), $B_i \geq 0$ is the strict transform of a rational divisor $B_0$ and $\mathbf{M}$ is a rational nef $b$-divisor. Then the sequence terminates.
\end{theor}
\begin{proof}
We follow the proof of \cite{OAI2}[Theorem 7.2] with the difficulty above. We divide it into several steps.\\
\\
\textbf{Step 1.} We reduce to terminal structures. Notice that a klt adjoint structure has only finitely many exceptional valuations with $a \leq 0$, and a crepant terminalization extracts exactly them by Chen, Liu and Wang in \cite{CLW}[Lemma 2.13 and Definition-Theorem 2.15]. Since the discrepancies do not decrease along the flips, after finitely many flips this set $\lbrace E_1,\cdots,E_l \rbrace$ does not change. Now we take terminalizations $h_i : \mathfrak{Y}_i \to (X_i,\mathcal{F}_i,B_i,\mathbf{M},c)$ which extract exactly the $E_j$. Their coefficients $b_{ij} = -a_i(E_j)$ do not increase in $i$. Moreover, the varieties $Y_i$ are $\mathbb{Q}$-factorial with klt singularities by \cite{CHLMSX}[Theorem 1.10].\\
\\
\textbf{Step 2.} We prove that only finitely many flips have a flipped locus with a component of codimension two. Let $\Sigma$ be such a component. After finitely many flips, the structure is terminal at the generic point of $\Sigma$. Indeed, a valuation with $a \leq 0$ and center $\Sigma$ is one of the $E_j$, hence we have that its discrepancy strictly increases.\\
\\
Let $v$ be the valuation of the blow-up of the origin of a smooth cover of order $e$ of the transverse germ at the generic point of $\Sigma$. Its discrepancy on $X_{i+1}$ is
\begin{center}
$\lambda = \frac{1}{e}(1 - ck_1 - \sum_j b_jm_j - J + \kappa) - \kappa$,
\end{center}
where $k_1$ and $m_j$ are the orders of the conormal determinant and of the boundary components on the cover as in Lemma \ref{local-conductor}, and $J \geq 0$ is the order of the nef defect of the nef part. The gap of the klt condition on $X_0$ bounds $e$, $k_1$, $m_j$ and $J$, thus $\lambda$ belongs to a fixed finite set $\mathcal{L}$ with $0 < \lambda \leq \tau(v)$. We fix $q$ such that $q\mathcal{L}$, $qc$ and $qB_0$ are integral. Since the coefficients $b_{ij}$ do not increase, after finitely many flips every term of the generic weights is constant. Now we compare $\mathfrak{Y}_i$ and $\mathfrak{Y}_{i+1}$. With the old coefficients $b_{ij}$ on $Y_{i+1}$, the difference of the adjoint divisors on a common model is effective by the negativity lemma, thus every discrepancy increases and the difficulty does not increase, as in \cite{OAI2}[Proposition 6.4]. Lowering the coefficients to $b_{i+1,j}$ does not increase it either. Since $0 < a_i(v) < \lambda = a_{i+1}(v)$ and $q(\tau(v) - \lambda)$ is an integer, the weight of $v$ drops by at least one, hence $d(\mathfrak{Y}_i)$ strictly decreases at every such flip, and by Lemma \ref{global-conductor} only finitely many such flips occur.\\
\\
\textbf{Step 3.} We treat the remaining flips. If $\Dim X_i = 3$, every flipped locus is a union of curves, which have codimension two. If $\Dim X_i = 4$, the remaining flips have flipped loci of dimension one, thus their flipping loci contain surfaces by the dimension inequality in \cite{OAI2}[Lemma 3.4], and the rank of the classes of surfaces in $H_4(X_i,\mathbb{Q})$ strictly decreases by \cite{OAI2}[Lemma 3.7]. Hence the sequence terminates.
\end{proof}
For the special termination, we need to control the induced maps on the strata. They are not flips in general (cf. the remark after Conjecture \ref{special-termination-conj}), thus we use the following weaker notion.
\begin{defin}\label{def-weak-flips}
A \textbf{sequence of weak flips} is a sequence of projective birational contractions $X_i \rightarrow Z_i \leftarrow X_{i+1}$ of normal projective varieties with klt adjoint structures $(X_i,\mathcal{F}_i,B_i,\mathbf{M},c)$ with adjoint divisors $L_i$, where the $\mathcal{F}_i$ are the birational transforms of one algebraically integrable foliation, such that:
\begin{enumerate}
\item[(1)] The coefficients of $B_i \geq 0$ belong to a fixed set satisfying the descending chain condition.
\item[(2)] $-L_i$ and $L_{i+1}$ are ample over $Z_i$.
\item[(3)] On a common model, the pull-back of $L_i$ minus the pull-back of $L_{i+1}$ is effective.
\item[(4)] The discrepancies strictly increase at the valuations with center in one of the two exceptional loci.
\end{enumerate}
Here we disregard the isomorphisms which do not change the boundary.
\end{defin}
Notice that if the foliation is the whole tangent sheaf, then $L_i = K_{X_i}+B_i+M_{X_i}$. If it has rank zero, then $L_i = T(K_{X_i} + \frac{1}{T}(B_i+M_{X_i}))$. In these two cases, the structures are generalized pairs.
\begin{propo}\label{weak-flips}
Every sequence of weak flips of rank one, rank two or corank one in dimension at most four is finite, if $c$, $B_i$ and $\mathbf{M}$ are rational. The same holds in dimension at most three if the foliation has rank zero or is the whole tangent sheaf.
\end{propo}
\begin{proof}
We divide the proof into two steps.\\
\\
\textbf{Step 1.} We prove that after finitely many steps, the maps are small with a fixed boundary. Suppose that a prime divisor $P$ is extracted by a weak flip. Then $a_i(P) < a_{i+1}(P) = -\coeff_PB_{i+1} \leq 0$ by (4). Thus $P$ is one of the finitely many valuations with negative discrepancy on the first model or one of the components of $B_0$, and every new extraction of $P$ strictly lowers its coefficient. By the descending chain condition, the extractions stop. Then the rank of the classes of divisors strictly decreases at every contraction of a divisor, and the coefficients become constant. Moreover, a divisor which is exceptional on both sides would contradict (3) and (4). Hence both contractions become small.\\
\\
\textbf{Step 2.} We prove that the remaining maps are finite in number. In dimension at most two, they are isomorphisms. Otherwise, we take a small crepant $\mathbb{Q}$-factorial quotient divisorial log terminal (qdlt) modification of the first model. Over each $Z_i$, the relative minimal model program with scaling of Cascini, Liu, Meng, Svaldi and Xie in \cite{CLMSX}[Theorem 4.6 and Lemma 3.4] ends with a small crepant morphism to $X_{i+1}$, which is the ample model. This is a non-empty finite sequence of klt flips with the same boundary, since a contracted curve of the source lifts to a curve on which the lifted adjoint divisor is negative. Thus an infinite sequence of weak flips gives an infinite sequence of flips. This contradicts to Theorem \ref{difficulty-termination} for the types (R), (Q) and (C), and to the termination of flips of generalized klt pairs of dimension at most three in \cite{CT}[Theorem 1.2] in the last two cases. Notice that for a foliation of rank one on threefolds, we first replace $X_i$ by $X_i \times A$ with $A$ an elliptic curve, with the pull-back of the foliation and of the boundary. This keeps all the conditions and gives the type (R).
\end{proof}
\subsection{The proof of the special termination}
Now we come to the main result of this section.
\begin{theor}\label{special-termination}
Let $n = 5$. Then Conjecture \ref{special-termination-conj} holds for $1 \leq r \leq 3$, if $c$, $\Theta_0$, $\mathbf{M}$ and $\mathbf{N}$ are rational.
\end{theor}
\begin{proof}
For a related restriction argument in the presence of scaling, compare
\cite{LiuMM}, v2, Lemma~13.4, Proposition~13.15,
Construction--Proposition~14.3 and Proposition~15.1
(see also v1, Remark~11.2 and Propositions~11.5, 11.7 and~13.1).
We use Proposition~\ref{weak-flips} on the induced maps.
Let $\mathfrak{B}_i = (Y_i,\mathcal{G}_i,\Theta_i,\mathbf{M}+c\mathbf{N},c)$ be the sequence of the conjecture, where $\mathcal{G}_i$ is induced by a dominant rational map to a variety $S_0$ of dimension $5-r$. Since $c$ and $\mathbf{N}$ are rational, we have that the nef part $\mathbf{M}+c\mathbf{N}$ is a rational nef $b$-divisor. Notice that the results of this section hold for every rational nef part, thus in order to simplify the notation we denote $\mathbf{M}+c\mathbf{N}$ again by $\mathbf{M}$. We divide the proof into several steps.\\
\\
\textbf{Step 1.} We lift the flips to qdlt models. We take a $\mathbb{Q}$-factorial qdlt modification of the first model in \cite{CHLMSX}[Theorem 3.6]. Then we lift every flip by the relative minimal model program over $Z_i$ in \cite{CLMSX}[Theorem 4.6], as in Step 2 of Proposition \ref{weak-flips}. By the condition (3) of the conjecture, the components of the reduced boundary are invariant. Each of them can be contracted only finitely many times, since its log discrepancy then becomes positive, thus after finitely many flips, we have flips of qdlt structures with a fixed finite set of components of the reduced boundary. It is enough to prove that the flipping and flipped loci do not intersect them after finitely many flips.\\
\\
\textbf{Step 2.} We prove that the induced foliations have the types (R), (Q) or (C). Let $V^{\nu}$ be the normalization of a stratum $V$ of the reduced boundary. By the adjunction in \cite{CHLMSX}[Theorems 1.8 and 4.1], it carries an lc adjoint structure $(V^{\nu},\mathcal{G}_V,\Delta_V,\mathbf{M},c)$ with adjoint divisor the restriction of the ambient one. Its coefficients belong to a fixed set satisfying the descending chain condition by \cite{CLSS}[Theorems 4.1 and 4.11]. Now let $E$ be a component of the reduced boundary. Its valuation restricts to $\mathbb{C}(S_0)$ as a multiple of a divisorial valuation $u$, with center a divisor $S_E$ on a model of $S_0$, thus $E$ carries the foliation of $E \dasharrow S_E$, and $\Dim S_E = 4-r$. There are three cases here:
\begin{enumerate}
\item[(1)] If $r = 1$, then we have a foliation of type (R). A further adjunction to an invariant divisor keeps the rank one, and to a noninvariant divisor gives the rank zero.
\item[(2)] If $r = 2$, then $S_E$ is a surface and the foliation is of type (Q). A further adjunction to an invariant divisor gives a foliation of corank one over a curve, of type (C). To a noninvariant divisor, it gives a foliation of rank one over the surface.
\item[(3)] If $r = 3$, then $S_E$ is a curve and the foliation is of type (C). A further adjunction to a noninvariant divisor keeps the corank one. To an invariant divisor, which lies over a point of the curve, it gives the whole tangent sheaf.
\end{enumerate}
Hence all the induced foliations have rank one, rank two or corank one in dimension at most four, or rank zero or the whole tangent sheaf in dimension at most three.\\
\\
\textbf{Step 3.} We make the induced structures klt. We argue by induction on the dimension of the strata. Suppose that the flipping and flipped loci do not intersect the smaller strata. For a stratum $V$, let $P_V = \sum_{E \nsupseteq V} E|_{V^{\nu}}$, where $E$ runs over the components of the reduced boundary which do not contain $V$. It is an effective rational Cartier divisor supported on the smaller strata, thus near the exceptional loci, it is pulled back from the base of the induced map. Let $0 < \varepsilon < T$ be a rational number. Then the structure with boundary $\Delta_V - \varepsilon P_V$ is effective and klt, since every lc place of the induced structure has its center in $\Supp P_V$ (cf. \cite{CHLMSX}[Lemma 3.2]).\\
\\
\textbf{Step 4.} We prove that the flips do not intersect $V$ after finitely many flips. Let $p_1$ and $p_2$ be the two projections of the normalized graph of $V^{\nu}_i \dasharrow V^{\nu}_{i+1}$, and $L_{V_i}$ be the adjoint divisor of the induced structure. By the functoriality of the adjunction, $C_i = p^*_1L_{V_i} - p^*_2L_{V_{i+1}}$ is the restriction of the effective comparison divisor of the ambient flip. Its support is the full inverse image of the two ambient exceptional loci, and the perturbation of Step 3 does not change it, thus the induced maps form a sequence of weak flips. By Step 2 and Proposition \ref{weak-flips}, we have that it is finite, and after its last step the effective divisor $C_i$ is linearly trivial on the projective graph. This implies $C_i = 0$, i.e., the flipping and flipped loci do not intersect $V$. By induction, they do not intersect any component of the reduced boundary, hence they do not intersect the non-klt locus of $\mathfrak{B}_i$.
\end{proof}
\section{The final foliated flips}\label{sec:final}
In this section, we prove Theorems \ref{main-general}(3) and \ref{main-fivefold}. Our purpose is to see that the final foliated flips terminate. The second important input is the following termination conjecture
\begin{conje}[Termination of foliated flips of rank $r$ in dimension $n$]\label{foliated-termination-conj}
Let $(\mathcal{G}_i,\Theta_i+\mathbf{L})$ be a sequence of $(K_{\mathcal{G}}+\Theta+L_Y)$-flips of lc generalized foliated pairs on projective $\mathbb{Q}$-factorial varieties $Y_i$ of dimension $n$, where $\mathcal{G}_i$ is algebraically integrable of rank $r$, $\mathbf{L}$ is an NQC nef $b$-divisor and $(Y_i,\Theta_i)$ is klt. Then the sequence of flips terminates.
\end{conje}
\begin{propo}\label{foliated-termination}
Conjecture \ref{termination-lower} for $m = r$ implies Conjecture \ref{foliated-termination-conj} of rank $r$ in every dimension. 
\end{propo}
\begin{proof}
We use the proof of \cite{CS2}[Theorem 1.1] with the nef part. By \cite{CHLX}[Theorem 2.5.1] and as in \cite{CS2}[Remark 3.3], any such sequence lifts to models with Property $(*)$ in \cite{ACSS}, where the foliation is induced by an equidimensional contraction. On these models, the flips become steps of a minimal model program of generalized lc pairs over the base of the contraction, which terminates as in \cite{CS2}[Lemma 2.5]. Now we recall this argument, in order to point out the changes with the nef part. On such a model, let $f : Y \to Z$ be the contraction and $G$ the associated divisor of Property $(*)$. Then we have that $(Y,\Theta+G+\mathbf{L})$ is generalized lc, and every flip is a flip of this pair over $Z$. As in \cite{CS2}[Lemma 2.5], there is a point $p \in Z$ such that infinitely many flips are not isomorphisms near the fiber over $p$. Let $\Sigma_Z$ be the associated divisor on $Z$, and $H$ be a general divisor on $Z$ such that $(Z,\Sigma_Z+H)$ is log smooth and $p$ is a stratum of $\Sigma_Z+H$. By Property $(*)$, the pair $(Y,\Theta+G+f^*H+\mathbf{L})$ is still generalized lc near this fiber, and every component of the fiber is an intersection of generalized lc centers of codimension one. Since $f^*H$ is trivial over $Z$, the flips are also flips of this pair, and thus the special termination applies to the components of the fiber, which have dimension $r$. Here we note three changes with the nef part: the modification with Property $(*)$ is \cite{CHLX}[Theorem 2.5.1], the adjunction to the centers is the adjunction of generalized pairs in \cite{BZ}[Definition 4.7], and the special termination is the one of NQC generalized pairs in \cite{LMT}[Theorem 1.2]. Notice that this proof only needs the termination of flips of NQC generalized lc pairs in dimension $r$, for the special termination on the fibers. It follows from Conjecture \ref{termination-lower} for $m = r$ by \cite{LMT}[Lemma 5.2]. Moreover, it holds by \cite{CT}[Theorem 1.2] when $r = 3$, and it is trivial when $r \leq 2$, since a small projective birational morphism of normal varieties of dimension at most two is an isomorphism.
\end{proof}
Since Conjecture \ref{foliated-termination-conj} is a statement on projective varieties, we first make the final flips global.
\begin{propo}\label{global-tail}
Assume Conjecture \ref{special-termination-conj} for the rank $r$ in dimension $n$. Then after finitely many flips, there are projective $\mathbb{Q}$-factorial models $h_i : Y_i \to X_i$, which are isomorphisms near the flipping loci, such that $(Y_i,B_{Y_i}+\mathbf{M})$ is generalized klt with $B_{Y_i}$ the strict transform of the noninvariant part of $B_i$. Moreover the generalized foliated pairs $(\mathcal{F}_{Y_i},B_{Y_i}+\mathbf{M}+\mathbf{N})$ are lc, and the induced maps are $(K_{\mathcal{F}_Y}+B_Y+M_Y+N_Y)$-flips.
\end{propo}
\begin{proof}
By Propositions \ref{compensation} and \ref{threshold-iteration}, we have $R_i|_{U_i} = 0$ and $(\mathcal{F}_i,B_i+\mathbf{M}+\mathbf{N})|_{U_i}$ is lc. Thus every flipping or flipped curve $\Gamma$ satisfies $(K_{X_i}+B_i+M_{X_i}).\Gamma = (K_{\mathcal{F}_i}+B_i+M_{X_i}+N_{X_i}).\Gamma$, and the flips are $(K_{\mathcal{F}}+B+M+N)$-flips on $U_i$. By the uniform gap theorem in \cite{CLSS}[Theorem 5.1] at the parameter one, there is $t_* < 1$ such that a generalized foliated pair $(\mathcal{G},\Theta+\mathbf{M}+\mathbf{N})$ on a variety $Y$ of dimension $n$, with $\Theta$ noninvariant with coefficients among those of $B_0$, is lc as soon as the structure $(Y,\mathcal{G},\Theta,\mathbf{M}+t_*\mathbf{N},t_*)$ is lc. Now let $h_i : Y_i \to X_i$ be a qdlt modification of $(X_i,\mathcal{F}_i,B_i,\mathbf{M}+t_*\mathbf{N},t_*)$ in \cite{CHLMSX}[Theorem 3.6]. As in the consequence (1), it only extracts invariant divisors, thus $(Y_i,B_{Y_i}+\mathbf{M})$ is generalized klt. Since $B_{Y_i}$ is at most the boundary of the modification, the structure $(Y_i,\mathcal{F}_{Y_i},B_{Y_i},\mathbf{M}+t_*\mathbf{N},t_*)$ is lc, and we get that $(\mathcal{F}_{Y_i},B_{Y_i}+\mathbf{M}+\mathbf{N})$ is lc. Since the structures at the parameters $t < 1$ are klt over $U_i$ and no component of $B_i|_{U_i}$ is invariant, we have that $h_i$ is an isomorphism over $U_i$ with $B_{Y_i} = B_i$ there. Thus we can extend $Y_i$ along the flips, by the original flips near the flipping loci and by isomorphisms elsewhere. Precisely, we fix one index $i$ with $h_i$ as above, and we glue as in Step 1 of Proposition \ref{threshold-iteration} with $F_j = X_j \setminus U_j$ for every $j \geq i$. We get that the next models $Y_j$ are projective and $\mathbb{Q}$-factorial, with $h_j$ an isomorphism over $U_j$, and the induced maps are flips of extremal rays. Notice that being generalized klt or lc is a local property, and $Y_j$ is locally isomorphic to $Y_i$ or to $U_j$, thus the properties above hold on every $Y_j$. Moreover, since the flipping and flipped curves are the original ones, we get that the induced maps are $(K_{\mathcal{F}_Y}+B_Y+M_Y+N_Y)$-flips.
\end{proof}
\begin{proof}[Proof of Theorem \ref{main-general}(3)]
By Proposition \ref{lifting}, we may assume that $(X,B+\mathbf{M})$ is $\mathbb{Q}$-factorial and generalized klt. By Proposition \ref{global-tail}, after finitely many flips we have $(K_{\mathcal{F}_Y}+B_Y+M_Y+N_Y)$-flips of lc algebraically integrable generalized foliated pairs of rank $r$ on projective $\mathbb{Q}$-factorial varieties of dimension $n$. Since $(Y,B_Y+\mathbf{M})$ is generalized klt and $Y$ is $\mathbb{Q}$-factorial, $(Y,B_Y)$ is klt. Thus the sequence terminates by Conjecture \ref{foliated-termination-conj} with $\mathbf{L} = \mathbf{M}+\mathbf{N}$.
\end{proof}
\begin{proof}[Proof of Theorem \ref{main-fivefold}]
Since $(X,B+\mathbf{M})$ is rational, the rational case of the conjectures is enough. By \cite{CT}[Theorem 1.2] and \cite{OAI2}[Theorem 1.1], Conjecture \ref{termination-lower} holds for the rational pairs with $m = 4$. Thus the case $d = 1$ is Theorem \ref{main-general}(1). Now let $d \geq 2$. In the case $d \leq 3$, we have $K_{S^{\prime}} \sim_{\mathbb{Q}} D_{S^{\prime}} \geq 0$ by Remark \ref{nonvanishing}, thus $\mathbf{N} = 0$ by Proposition \ref{compensation}. In the case $d = 4$, we do not use any hypothesis on the Kodaira dimension of the base. Indeed, the base $S$ is a smooth projective fourfold, thus a minimal model program of $S$ is a sequence of divisorial contractions and flips of rational pairs of dimension four, and Conjecture \ref{termination-lower} applies to it. Hence Proposition \ref{compensation} gives a nef $\mathbb{Q}$-Cartier $b$-divisor $\mathbf{N}$, and we can see that it is rational and NQC. In both cases, by Theorem \ref{special-termination} we have that Conjecture \ref{special-termination-conj} holds in the rational case for $r = 5-d$ with the nef part $\mathbf{M}+c\mathbf{N}$. By Proposition \ref{foliated-termination}, Conjecture \ref{foliated-termination-conj} holds for $r = 5-d \leq 3$. Thus the sequence terminates by Theorem \ref{main-general}(3).
\end{proof}
\section{Question and future studies:}\label{sec:question}
There is an interesting question which arises from the theorems above.\\
\\
\textbf{Question}. Could we have any way to prove termination of flips for rationally connected varieties ? Notice that in this case the base of the MRC fibration is a point, thus the foliation is the whole tangent sheaf and our method does not apply.
\bibliographystyle{amsplain}

\end{document}